\documentclass[11pt,letterpaper]{article}
\usepackage[margin=1in]{geometry}
\usepackage[T1]{fontenc}
\usepackage{lmodern}
\usepackage{amsmath,amssymb,amsthm,mathtools,booktabs,array}
\usepackage{mathrsfs}
\usepackage[hidelinks]{hyperref}
\newcommand{\cpx}{\operatorname{cpx}}
\newcommand{\rk}{\operatorname{rk}}
\newcommand{\T}{\mathcal T}
\newcommand{\J}{\mathscr J}

\newcommand{\dom}{\operatorname{dom}}
\newtheorem{theorem}{Theorem}[section]
\newtheorem{lemma}[theorem]{Lemma}
\newtheorem{proposition}[theorem]{Proposition}
\newtheorem{corollary}[theorem]{Corollary}
\theoremstyle{definition}

\theoremstyle{remark}
\newtheorem{remark}[theorem]{Remark}
\title{Maximal Subsemigroups of Complexity $n$ in\\ Transformation Monoids of Complexity $2n+1$}
\author{Chrystopher L. Nehaniv\\[0.4em]
{\small University of Waterloo}\\
{\small 200 University Avenue West}\\
{\small Waterloo, Ontario N2L 3G1, Canada}}
\date{\small 30 November 2026}
\begin{document}
\maketitle
\begin{center}
{\itshape To John Rhodes, with gratitude and belated best wishes on his prime 89th birthday}
\end{center}
\vspace{-0.6em}
\begin{abstract}

For every positive integer $n$ we construct a finite transformation monoid $S_n$ with a regular $\J$-class $J_n$ such that $M_n=S_n\setminus J_n$ is a maximal proper subsemigroup, $\cpx(S_n)=2n+1$, and $\cpx(M_n)=n$, where $\cpx$ denotes Krohn--Rhodes group complexity. This realizes the sharpness assertion in John Rhodes' \emph{Applications of Automata Theory and Algebra} (World Scientific, 2010), Theorem~3.29a(2), for the maximal-subsemigroup bound $\cpx(S)\leq 2\cpx(M)+1$, giving explicit examples of what Rhodes called \emph{genius jumps}. An asymmetric three-block recursion builds the upper row actions, while a middle $\J$-class couples them to lower column actions. Deleting this class leaves a monoid dividing a direct product of two monoids of complexity $n$. A chain of $2n+1$ nontrivial subgroup levels linked by critical dependencies in the sense of Derets and Nehaniv gives the matching lower bound for $S_n$. At the middle--lower interface, an idempotent-product translator word induces a transposition, and the lower symmetric group is the normal closure of the subgroup generated by this transposition. The group-bearing depth bound gives the matching upper bound. The construction and proofs are uniform in $n$.

\end{abstract}

\begin{quote}
\small
\noindent\textbf{2020 Mathematics Subject Classification.} Primary 20M35; Secondary 68Q70, 20M20, 20M10, 20M17, 20M12.

\smallskip
\noindent\textbf{Key words and phrases.} Krohn--Rhodes complexity, maximal subsemigroup, transformation monoid, regular $\J$-class, critical dependency, genius jump.
\end{quote}

\section{Introduction and main result}
The complexity of a finite semigroup can decrease substantially upon passage to a maximal proper subsemigroup. Rhodes \cite[Theorem~3.29a(1), p.~30]{RhodesBook} gives the general bound: if $M$ is a maximal proper subsemigroup of a finite semigroup $S$, then
$\cpx(M)\leq\cpx(S)\leq 2\cpx(M)+1$.
A proof of this bound, following Rhodes' approach, is given in Theorem~\ref{thm:rhodes-bound}.
Part~(2) of Rhodes' Theorem~3.29a asserts sharpness for every positive integer $n$, i.e., the existence of a pair with $\cpx(M)=n$ and $\cpx(S)=2n+1$. Rhodes refers to an example for $n=1$ and mentions a general construction, noting that not all its details had been rigorously checked. Rhodes' unpublished handwritten manuscript from 1970 (4~Place du Petit Pont, Paris) \cite{RhodesParis} describes the construction of a semigroup of complexity $3$ with a maximal subsemigroup of complexity $1$. The general iteration schema was later discussed by Rhodes with the author in St.~Albans, England, U.K., in May 2011, leading to further insights recorded in notes and sketches \cite{RhodesNotes}, although the iteration was not completed in those notes. Here we give a uniform, explicit transformation-monoid construction and a detailed proof of the sharpness assertion, in which $M$ is obtained by deleting a single regular $\J$-class.
The approach envisaged in the May 2011 notes \cite{RhodesNotes}, which inspired the present construction, alternates Rees matrix constructions with the adjunction of groups of units via linked left and right actions. In contrast, the present construction is given directly in terms of generators of transformation monoids. Associativity is therefore immediate, without the need to verify the linked equations at each stage of the construction.

In the context of evolution, Rhodes calls extremal increases of the form $n\mapsto 2n+1$ \emph{genius jumps} \cite[\S 6.92, pp.~216--217]{RhodesBook}. Such jumps illustrate how linking previously developed but separate structures, each of complexity $n$, can produce a system whose complexity is more than twice that of the original system. Nehaniv and Rhodes develop the relation between algebraic complexity and the growth of biological complexity in \cite{NR1999,NR2000}. The former addresses bounds on complexity growth in evolution; the latter develops an axiomatic account of hierarchical biological complexity and discusses bounds on evolutionary increases, including genius jumps, as well as intervals of more gradual growth. Here we realize extremal jumps for the subsemigroup inclusion order, i.e., there is no intermediate subsemigroup between $M_n$ and $S_n$.

\begin{theorem}[Main Theorem: Existence of Genius Jumps]\label{thm:main}
For every integer $n\geq1$ there exists a finite faithful
transformation monoid $(X_n,S_n)$ with a common fixed point
$*$ and a regular $\J$-class $J_n$, such that the constant
transformation onto $*$ belongs to $S_n$ (and hence is its
zero), $M_n=S_n\setminus J_n$ is a maximal proper
subsemigroup of $S_n$, and
\[
\cpx(S_n)=2n+1,\qquad \cpx(M_n)=n.
\]
One may take $|X_n|=2(n+2)3^{n+1}+1$. In the constructed representation, the critical-dependency lower bound for $S_n$ is attained by a chain with $2n+1$ subgroup levels. Moreover, $M_n$ divides a direct product of two monoids, each of complexity $n$.
\end{theorem}

The proof is entirely algebraic. Section~\ref{sec:geometry} explains how the construction couples two systems operating in parallel. Section~\ref{sec:rows} constructs the row monoids and proves the identities necessary for maximality. Sections~\ref{sec:coupled} and~\ref{sec:lower} introduce the middle and lower actions. Section~\ref{sec:parallel} proves closure and parallelization; Sections~\ref{sec:max} and~\ref{sec:complexity} establish maximality and the exact complexity. A notation guide is provided before the references.

\section{Conventions and complexity bounds}\label{sec:prelim}
All semigroups and sets in this paper are finite. A semigroup $U$ divides $V$ if it is a homomorphic image of a subsemigroup of $V$, written $U\prec V$. The Krohn--Rhodes complexity $\cpx(S)$ is the least $m\geq0$ such that
\[
 S\prec A_0\wr G_1\wr A_1\wr\cdots\wr G_m\wr A_m,
\]
where the factors are finite transformation semigroups, the $A_i$ are aperiodic (all their subgroups are trivial), the $G_i$ are nontrivial permutation groups, and $\wr$ denotes the wreath product of transformation semigroups. Here $S^1$ denotes $S$ with an identity adjoined if necessary. Transformations act on the right, so $x(st)=(xs)t$. For a transformation $s$ of $X$, write $Xs=\{xs:x\in X\}$ and $\rk(s)=|Xs|$. Write $E(S)$ for the idempotents of $S$ and $H(e)$ for the maximal subgroup with identity $e\in E(S)$. We use the natural partial order on idempotents: for $e,f\in E(S)$, $f\leq e$ if and only if $fe=ef=f$, and $f<e$ if $f\leq e$ and $f\neq e$. We use Axiom~I for complexity \cite[(3.17a), p.~25]{RhodesBook}: complexity is monotone under division and
\[
\cpx(U\times V)=\max\{\cpx(U),\cpx(V)\}.
\]
In particular, the axiom gives
\[
S\prec A\times B\quad\Longrightarrow\quad\cpx(S)\leq\max\{\cpx(A),\cpx(B)\}.
\]
We write $\T(A)$ for the full transformation monoid on a set $A$, $\operatorname{Sym}(A)$ for its symmetric group, and $\mathbb Z_k$ for a cyclic group of order $k$.

The general inequality in the introduction is Rhodes'
Theorem~3.29a(1) \cite[p.~30]{RhodesBook}. He indicates
that its proof uses the classification of maximal subsemigroups
and the Generalized Embedding Theorem (GET)
\cite[Chaps.~7.3 and 6.3, respectively]{MLS}. For completeness, we give a proof using the Ideal Theorem to establish the complexity inequality needed in Rhodes' argument.

\begin{theorem}[Rhodes' maximal-subsemigroup bound]\label{thm:rhodes-bound}
Let $M$ be a maximal proper subsemigroup of a finite semigroup $S$. Then
\[
\cpx(M)\leq\cpx(S)\leq 2\cpx(M)+1.
\]
\end{theorem}
\begin{proof}
Put $m=\cpx(M)$.
The fact that the complement of $M$ is contained in one $\J$-class, used in the classification cited by Rhodes, follows directly from maximality: if $x,y\in S\setminus M$, then $S=\langle M,x\rangle=\langle M,y\rangle$. A word for $y$ over $M\cup\{x\}$ must contain $x$, and conversely a word for $x$ over $M\cup\{y\}$ must contain $y$. Hence $x\mathrel{\J}y$. Write $J$ for their common $\J$-class, $V=S^1JS^1$ for the ideal consisting of $J$ and the classes strictly below it, and $I=V\setminus J$. Then $I\subseteq M$ and $S=M\cup V$. If $I$ is empty, $V$ has only one $\J$-class, so $\cpx(V)\leq1\leq m+1$. Otherwise $I$ is an ideal and the principal factor $V/I$ has at most one nonzero $\J$-class, so $\cpx(V/I)\leq1$. The Ideal Theorem \cite[Theorem~4.9.17]{RS} gives
\[
 \cpx(V)\leq\cpx(I)+\cpx(V/I)\leq m+1.
\]

The complexity inequality needed here, with the hypotheses in Rhodes' application of GET, is the following: if $S=T\cup V$ with $T$ a subsemigroup and $V$ an ideal of $S$, then $\cpx(S)\leq\cpx(T)+\cpx(V)$. It follows from the Ideal Theorem: $S/V$ is a homomorphic image of $T$ with a zero adjoined if necessary, and adjoining a zero does not increase complexity (indeed, $T^0$ divides $T\times\{0,1\}$, where $\{0,1\}$ is the two-element semilattice). Thus $\cpx(S/V)\leq\cpx(T)$ and $\cpx(S)\leq\cpx(V)+\cpx(T)$. Taking $T=M$, we obtain $\cpx(S)\leq m+(m+1)=2m+1$.
The lower bound $\cpx(M)\leq\cpx(S)$ follows from monotonicity under taking subsemigroups.
This proof avoids the Generalized Embedding Theorem.
\end{proof}

Rhodes \cite[Proposition~3.31, pp.~30--31]{RhodesBook} defines the spectrum of a transformation semigroup $(X,S)$ by
\[
 \operatorname{Spec}(X,S)=\{\rk(s):s\in S,\ \rk(s)>1\}.
\]
His spectrum bound is $\cpx(S)\leq |\operatorname{Spec}(X,S)|$. For a faithful action, we use the following refinement of that bound. Let $d_G(S)$ denote the greatest number of $\J$-classes containing nontrivial subgroups in a strict $\J$-chain. By the Depth Decomposition Theorem \cite[Theorem~4.9.15]{RS}, $\cpx(S)\leq d_G(S)$.

\begin{lemma}[Group-bearing rank upper bound]\label{lem:rank}
If $(X,S)$ is a faithful transformation semigroup, then $d_G(S)$, and hence $\cpx(S)$, is at most the number of distinct ranks at which nontrivial subgroups of $S$ occur. Rank one never contributes; if every element fixes a common point $*$, rank two does not contribute either.
\end{lemma}
\begin{proof}
Rank is constant on each $\J$-class and decreases strictly along a strict chain of regular $\J$-classes. Indeed, if idempotents $e,f$ satisfy $e=afb$ for $a,b\in S^1$ and $\rk(e)=\rk(f)$, then $b$ maps $Xf$ bijectively onto $Xe$. For $y\in Xf$, $(yb)afb=yb$, so $ybaf=y$ by injectivity of $b$ on $Xf$. Hence $fbeaf=f$, and $e\mathrel{\J}f$. Applying this to idempotents in the group-bearing classes proves the rank bound on $d_G(S)$. A subgroup with identity $e$ acts faithfully by permutations of $Xe$: each member $h$ satisfies $eh=h$, so its restriction determines it on $X$. A permutation group on at most two points fixing a common point is trivial; a permutation group on one point is always trivial. This proves both exclusions.
\end{proof}

\paragraph{Idempotent-product translators and critical dependencies.}
We recall the definitions and the lower bound of Derets and Nehaniv \cite[Section~1, Theorem~1.2]{DN}. Let $(X,S)$ be a finite faithful right transformation semigroup and let $G_1,\ldots,G_m$ be nontrivial subgroups of $S$ with respective identity idempotents $e_1,\ldots,e_m$ satisfying
\[
 e_1>\cdots>e_m,\qquad X_1\supsetneq\cdots\supsetneq X_m,\qquad X_i=Xe_i.
\]
For $1\leq i<m$ define
\begin{align*}
 \mathcal O_{i+1}&=\{X_{i+1}g:g\in G_i\},\\
 \mathcal I_{i+1}&=\{f\in E(S):Xf=X_if\in\mathcal O_{i+1}\}.
\end{align*}
An \emph{idempotent translator} is an element of $\mathcal I_{i+1}$. A \emph{translator word} is a nonempty finite product of these idempotents. Such a word need not induce a permutation of $X_{i+1}$. We use precisely those words that return $X_{i+1}$ bijectively to itself, and call their induced permutations the idempotent-product translator permutations. In such a word every intermediate image of $X_{i+1}$ belongs to $\mathcal O_{i+1}$, since ranks cannot increase and each translator has image of cardinality $|X_{i+1}|$.
Their group is
\[
 \mathrm{Tr}_{i+1}=\{w|_{X_{i+1}}:w\in\langle\mathcal I_{i+1}\rangle,
     \ X_{i+1}w=X_{i+1},\ w|_{X_{i+1}}\text{ bijective}\}
 \leq\operatorname{Sym}(X_{i+1}).
\]
It contains the identity (induced by $e_{i+1}\in\mathcal I_{i+1}$), is closed under composition, and is a group since it is a finite submonoid of a permutation group. Each of its permutations has a unique representative in $H(e_{i+1})$, obtained by sandwiching a representing word $w$ as $e_{i+1}we_{i+1}$: this element has the kernel and image of $e_{i+1}$ and induces the given permutation there. A positive power of it is $e_{i+1}$, so it belongs to the group with identity $e_{i+1}$ in $S$. Write $\widehat{\mathrm{Tr}}_{i+1}$ for the resulting subgroup of $H(e_{i+1})$. In particular, if $w$ induces the restriction of $h\in G_{i+1}$, then $e_{i+1}we_{i+1}=h$.

The step $G_i\to G_{i+1}$ is an \emph{essential dependency} if $G_{i+1}\leq\widehat{\mathrm{Tr}}_{i+1}$, following Rhodes \cite[Theorem~4.11a, p.~50]{RhodesBook}. It is a \emph{critical dependency} if
\[
 \langle (\widehat{\mathrm{Tr}}_{i+1}\cap G_{i+1})^{G_{i+1}}\rangle=G_{i+1},
\]
where $\langle K^G\rangle$ denotes the normal closure of a subgroup $K$ in $G$. An essential dependency is in particular critical.

\begin{theorem}[Critical-dependency lower bound of Derets--Nehaniv {\cite[Theorem~1.2]{DN}}]\label{thm:CD}
Let $(X,S)$ be a finite faithful transformation semigroup with nontrivial subgroups $G_1,\ldots,G_m$ whose identities satisfy $e_1>\cdots>e_m$ and whose images satisfy $Xe_1\supsetneq\cdots\supsetneq Xe_m$. If every successive step $G_i\to G_{i+1}$ is a critical dependency as defined above, then $\cpx(S)\geq m$.
\end{theorem}
We invoke this theorem without reproducing its proof. The subgroups $G_i$ need not be maximal; they may be proper subgroups of $H(e_i)$. The length of a dependency chain is the number $m$ of subgroup levels, not the number $m-1$ of dependency steps. A single transposition in the translator subgroup suffices at a symmetric-group level, since transpositions form one conjugacy class and generate the symmetric group. For a two-point symmetric group this also establishes an essential dependency.

\section{Coupling independent systems operating in parallel}\label{sec:geometry}

This section is an informal preview of the construction; the symbols
for the coupled row and column actions and the lower transformations
are defined formally in Sections~\ref{sec:coupled} and~\ref{sec:lower}.

The construction uses a Cartesian product of two finite sets, together
with an additional fixed sink point. We visualize the Cartesian product
as a rectangular array, with the first coordinate indexing the rows
and the second indexing the columns. The upper hierarchy acts
vertically by transforming the first coordinate while leaving the
second unchanged. The lower hierarchy acts horizontally on subsets of
individual rows. The middle $\J$-class $J_n$ couples these two directions
of action: the transformation applied to the second coordinate depends
on the image of the first coordinate under its transformation.

The two hierarchies have different internal structures. In the vertical
direction, the row set is constructed recursively, with each successive
level comprising three \emph{disjoint copies} of the row set at the
preceding level. A cyclic group permutes these copies, and a retraction
incorporates the action of a group from the preceding level. In the
horizontal direction, symmetric groups act on successively nested
column subsets. The translates of the next smaller subset under the
current symmetric group are all the subsets obtained by omitting one
point from the current set, and hence are \emph{overlapping translates}.
In both hierarchies, essential dependencies between successive group
levels are established by suitable idempotent transformations between
these copies or translates.

Each hierarchy thus contributes $n$ dependent group levels. The middle
$\J$-class $J_n$ provides an additional group level, coupling transport
between rows with changes of column copy. It is linked to the upper
hierarchy by an essential dependency and to the lower hierarchy by a
critical dependency, thereby connecting the two hierarchies into a
single chain of $2n+1$ group levels.

After deletion of $J_n$, every remaining transformation can be
represented by independent transformations of the two coordinate sets,
allowing partial transformations of the first coordinate and sending
pairs with undefined first-coordinate images to the sink. The resulting
monoid divides a direct product of two monoids of complexity $n$,
so that their complexities combine by taking the maximum rather than
the sum. It is this coupling of two otherwise parallel hierarchies
through a single $\J$-class that underlies the genius jump.

\paragraph{Upper levels: three copies and a twisted return.}
Starting from a nine-point row set $C_1$, each extension replaces $C_i$ by
three disjoint, labelled copies,
\[
  C_{i+1}=\bigl(C_i\times\{0\}\bigr)\;\dot\cup\;
  \bigl(C_i\times\{1\}\bigr)\;\dot\cup\;
  \bigl(C_i\times\{2\}\bigr).
\]
The new group generator $\tau$ cyclically permutes the copies.  The
retraction $p$ brings all three copies back to copy zero, but uses the
preceding group's generator $a_i$ in identifying copy one with copy zero:
\[
 (x,0)p=(x,0),\qquad (x,1)p=(xa_i,0),\qquad (x,2)p=(x,0).
\]
If $q=\tau^{-1}p\tau$, a point of the distinguished copy makes the
round trip
\[
 (x,0)\xrightarrow{\ q\ }(x,1)
       \xrightarrow{\ p\ }(xa_i,0),
 \qquad pqp=\lambda_i(a_i).
\]
Thus moving to another copy and returning produces the old group's
action; this is the upper essential dependency.  Repetition embeds the
older row sets as the zero-copies $C_i^{(n)}\subseteq C_n$.  When the column
set $B$ is attached, the corresponding group acts on
$(C_i^{(n)}\times B)\cup\{*\}$ by moving rows and leaving column labels
and the fixed point $*$ unchanged.

\paragraph{The seed and the middle coupling.}
In $C_1$, the involution $d_1$ transports the five-point image
$Y=\{1,4,5,7,8\}$ of $e_1$ to
$Z=Yd_1=\{0,3,5,6,8\}$.  Retraction onto $Y$, transport to $Z$, and
return to $Y$ give the cycle $(1\ 7\ 4)$, fixing $5$ and $8$.
To turn this row cycle into a more substantial interface, attach to each
row two labelled copies $A$ and $A'$ of a $k$-point column set, where
$k=n+2$ and $B=A\mathbin{\dot\cup}A'$.  The middle idempotent $E$
selects one column copy at each of the five rows:
\[
 X_nE=\bigl((Y\setminus\{4\})\times A\bigr)
       \;\dot\cup\;\bigl(\{4\}\times A'\bigr)\;\dot\cup\;\{*\}.
\]
Here the seed rows are understood inside the nested zero-copy in $C_n$.
The lift $\widehat d=\widehat d_n$ of the seed involution transports this image to the
corresponding $Z$-image, and $E'=\widehat d E\widehat d$ retracts onto that transported
image.  The return word $g=EE'E$ permutes the active rows
$1\to7\to4\to1$, but also transports column labels between $A$ and
$A'$.  If $\sigma=(0\ 1\ 2)$ acts on the labels, then $g^3$ induces
$\sigma^2$ within each of these three row fibres.  Hence $g$ has order
nine.  The point is that a tour through three row fibres does not return
the column labels unchanged: the middle group remembers both kinds of
motion.

\paragraph{Lower levels: overlapping column translates.}
The highest lower group acts on
$X_nF=(\{1\}\times B_0)\cup\{*\}$, where
$B_0=A\setminus\{2\}$ has $n+1$ points.  Under the middle cyclic group
$\langle g\rangle$, this lower image moves through nine images: one
chooses one of the three active rows $1,7,4$ and omits one of the three
marked column labels $0,1,2$ (using primed labels on row $4$).
The three idempotents $L_0,L_1,L_2$ select the row-$1$ images with,
respectively, $2,0,1$ omitted.  A round trip through these images gives
\[
 FL_1L_2L_0F=\overline{(0\ 1)},
\]
where the overline denotes the lift to $X_n$ of the transposition $(0\ 1)$
on $B_0$, as defined in Section~\ref{sec:lower}. Thus a transposition of
the lower column set is obtained from middle-level translators.  The symmetric group on $B_0$ is the normal closure of the subgroup generated by this transposition;
this is the critical, rather than necessarily essential, interface.
Below it, let $B_r$ comprise the first $r$ points of $B_0$
($2\leq r\leq n+1$), so $B_{n+1}=B_0$.  Then
$G_{\mathrm{low},r}\cong\operatorname{Sym}(B_r)$ acts on
$(\{1\}\times B_r)\cup\{*\}$. For $r\geq3$, the subset
$B_{r-1}\subsetneq B_r$ is obtained by deleting one point. The $r$ translates
$B_r\setminus\{b\}$, for $b\in B_r$, of $B_{r-1}$ are pairwise overlapping;
suitable elementary idempotent collapses between them realize transpositions
of $B_{r-1}$.
These provide the remaining essential dependencies.

\paragraph{Why deletion produces a jump.}
Each of the two hierarchies comprises $n$ nontrivial group levels.  The row-dependent choice between $A$ and $A'$ in $J_n$ makes them
part of one chain with the intervening cyclic group of order nine.  Upon
deleting $J_n$, the surviving upper maps act on rows alone, while every
nonzero lower map has a single output row and a uniform column action.
These actions can then be represented in parallel: $M_n$ divides a
direct product of two monoids of complexity $n$ (Proposition~\ref{prop:parallel}).
Thus adjoining the one middle $\J$-class couples two parallel hierarchies
into a hierarchy of complexity $2n+1$.
\par

\section{The row monoids}\label{sec:rows}
\subsection{The nine-point seed}
Let $C_1=\{0,1,\ldots,8\}$. Define the transformations in two-row mapping notation, with each point $i$ above its image $id_1$ or $ie_1$, respectively:
\[
 d_1=\left[\begin{array}{ccccccccc}
 0&1&2&3&4&5&6&7&8\\
 1&0&2&4&3&5&7&6&8
 \end{array}\right],\qquad
 e_1=\left[\begin{array}{ccccccccc}
 0&1&2&3&4&5&6&7&8\\
 4&1&1&7&4&5&1&7&8
 \end{array}\right].
\]
Equivalently, in the attractor-cycle notation of Egri-Nagy and Nehaniv \cite{EN2025}, these transformations are
\[
 d_1=(0,1)(3,4)(6,7),\qquad e_1=[0,4][2\mid6,1][3,7].
\]
Here an isolated bracketed expression $[x_1\mid\cdots\mid x_s,y]$ maps each $x_i$ to the fixed point $y$ (with $[x,y]$ for a single incoming branch); omitted points are fixed. This notation makes the nontrivial fibres of $e_1$ immediately visible.
Set $T_1=\langle d_1\rangle$, $Q_1=\langle d_1,e_1\rangle$ and $K_1=Q_1\setminus T_1$. The identities of the monoids are included. Write $Y=C_1e_1=\{1,4,5,7,8\}$ and $Z=Yd_1=\{0,3,5,6,8\}$. The element $d_1$ is an involution and $e_1$ is an idempotent. Put $e'_1=d_1e_1d_1=[2\mid7,0][1,3][4,6]$ in attractor-cycle notation. The following restrictions show that each generator of $Q_1$ maps each of $Y,Z$ bijectively onto one of $Y,Z$:
\[
\begin{array}{c|cc}
 &\text{image of }Y&\text{image of }Z\\\hline
 d_1&Z&Y\\
 e_1&Y&Y\\
 e'_1&Z&Z
\end{array}
\]
Indeed, $e_1$ fixes $Y$, and sends the ordered tuple $(0,3,5,6,8)$ to $(4,7,5,1,8)$; the assertion for $e'_1$ follows by conjugation. Every word containing $e_1$ therefore has rank five, and every word not containing $e_1$ is in $T_1$. Hence $K_1$ is an ideal of $Q_1$, consisting exactly of its rank-five elements. Moreover,
\[
(e_1e'_1e_1)|_Y=(1\ 7\ 4),
\]
with 5 and 8 fixed. On the entire row set $C_1$, the same product is
\[
 e_1e'_1e_1=([0,1],[2\mid6,7],[3,4])
\]
in attractor-cycle notation, displaying the cycle $(1,7,4)$ and the branches entering it. Here and below ordinary cycle notation indicates the permutation on the specified image. The monoid $T_1$ is the cyclic group $\mathbb Z_2$. Its generator will also be denoted $a_1=d_1$.

\subsection{The asymmetric three-block extension}
Suppose $C_i,T_i,Q_i,e_i,d_i,a_i$ are defined, where $a_i$ generates the group of units of $T_i$. Form
\[
 C_{i+1}=C_i\times\{0,1,2\},\qquad
 (x,j)\tau=(x,j+1\bmod 3).
\]
The idempotent $p$ has image $C_i\times\{0\}$ and is defined by
\[
(x,0)p=(x,0),\quad (x,1)p=(xa_i,0),\quad (x,2)p=(x,0).
\]
For any transformation $f$ of $C_i$, define $\lambda_i(f)$ by applying $p$ followed by $f$ on copy zero. Thus
\[
(x,j)\lambda_i(f)=(xa_i^{\delta(j)}f,0),
\qquad \delta(0)=\delta(2)=0,\quad\delta(1)=1.
\]
This is an injective semigroup homomorphism on the full transformation monoid of $C_i$, not a unital embedding into the larger transformation monoid. In particular $\lambda_i(1)=p$ and
\begin{equation}\label{eq:liftmult}
\lambda_i(f)\tau^j\lambda_i(t)=\lambda_i(fa_i^{\delta(j)}t)
\qquad(j=0,1,2).
\end{equation}
Define
\begin{align*}
T_{i+1}&=\langle\tau,\lambda_i(T_i)\rangle, &
Q_{i+1}&=\langle\tau,\lambda_i(Q_i)\rangle,\\
e_{i+1}&=\lambda_i(e_i),&d_{i+1}&=\lambda_i(d_i),& a_{i+1}&=\tau.
\end{align*}
For $1\leq i\leq n$, write $\lambda_{i,n}$ for the composite of the successive lifts from $C_i$ into $C_n$, with $\lambda_{n,n}$ the identity. Thus $\lambda_{i,i+1}=\lambda_i$. The lift $\lambda_{1,n}$ represents transformations of the seed on the distinguished zero-copy of $C_1$ in $C_n$. Write
\[
 C_i^{(n)}=C_i\times\{0\}^{n-i}\subseteq C_n
\]
for the corresponding zero-copy embedding of the row set, with the empty sequence of zero coordinates omitted when $i=n$. The images of $e_n$ and $d_ne_nd_n$ in $C_1^{(n)}$ are identified with the original sets $Y$ and $Z$. We use their original point labels without ambiguity.

\begin{lemma}[Normal forms and rank gap]\label{lem:rowforms}
For every $n\geq1$, $T_n$ is a submonoid of $Q_n$, the group of units of $Q_n$ is $\langle a_n\rangle$ (of order two for $n=1$ and three for $n>1$), and
\begin{align*}
|C_n|&=9\cdot3^{n-1},\\
\{\rk(t):t\in T_n\}&=\{9\cdot3^j:0\leq j<n\}.
\end{align*}
The complement $K_n=Q_n\setminus T_n$ is an ideal, is generated relative to $T_n$ by $e_n$, and consists of all rank-five elements of $Q_n$. In particular, $Q_n=\langle T_n,e_n\rangle$ and every word involving $e_n$ has rank five.
\end{lemma}
\begin{proof}
At the extension step, \eqref{eq:liftmult} shows that every element of $Q_{i+1}$ is either a power of $\tau$ or has the form
\begin{equation}\label{eq:normal}
\tau^u\lambda_i(f)\tau^v,\qquad f\in Q_i,\quad u,v\in\{0,1,2\}.
\end{equation}
Conversely, every such expression lies in $Q_{i+1}$. The same description holds for $T_{i+1}$ with $f\in T_i$. The rank of \eqref{eq:normal} equals $\rk(f)$, whereas powers of $\tau$ have rank $3|C_i|$. Inductively this gives precisely the stated ranks and units, and proves $K_{i+1}$ consists of the expressions \eqref{eq:normal} with $f\in K_i$. Products involving these expressions reduce, by \eqref{eq:liftmult}, to lifts of products involving $K_i$; they therefore remain in $K_{i+1}$. Finally, since the lift is a homomorphism, $Q_i=\langle T_i,e_i\rangle$ implies $Q_{i+1}=\langle T_{i+1},e_{i+1}\rangle$. The seed supplies the induction base.
\end{proof}

\subsection{The upper dependency chain}
\begin{lemma}\label{lem:upper}
The row monoid $T_n$ has a chain of $n$ nontrivial subgroup levels with $n-1$ essential dependencies. Its lowest group is the lift of $\langle d_1\rangle$, with identity $b_n=\lambda_{1,n}(1_{C_1})$ and generator $d_n$. Moreover, $e_n<b_n$, and $\cpx(T_n)=n$.
\end{lemma}
\begin{proof}
For $n=1$ the assertion is immediate: the group is $\langle d_1\rangle$ with identity $1_{C_1}$ and image $C_1$. In general, the row groups and their identities, indexed in descending order $i=n,n-1,\ldots,1$, are
\[
 R_i=\lambda_{i,n}(\langle a_i\rangle),\qquad
 b_{i,n}=\lambda_{i,n}(1_{C_i}),\qquad C_nb_{i,n}=C_i^{(n)}.
\]
The group $R_1$ has order two, acting on $C_1^{(n)}$ as $d_1$; for $i\geq2$, $R_i$ has order three, cycling the three copies of $C_{i-1}$ in $C_i^{(n)}$. These are actual subgroups of $T_n$, since the lifts are injective homomorphisms. The identities satisfy $b_{i,n}<b_{i+1,n}$ for $i<n$: before applying $\lambda_{i+1,n}$ this is the strict inequality $\lambda_i(1_{C_i})<1_{C_{i+1}}$, and injective homomorphisms preserve the natural order of idempotents and its strictness.

At the extension from $i$ to $i+1$, the group $\langle\tau\rangle$ has identity $1_{C_{i+1}}$ and image $C_{i+1}$, and the next group $\lambda_i(\langle a_i\rangle)$ has identity $p=\lambda_i(1_{C_i})$ and image $C_i\times\{0\}$. The orbit of the latter image is
\[
 \{C_i\times\{j\}:j=0,1,2\}.
\]
The idempotents $p$ and $q=\tau^{-1}p\tau$ have images $C_i\times\{0\}$ and $C_i\times\{1\}$, respectively, and map the entire larger image $C_{i+1}$ onto these sets. Thus both are translators, and on copy zero
\[
(x,0)qp=(xa_i,0).
\]
In particular $pqp=\lambda_i(a_i)$, so the translator subgroup contains the entire lifted cyclic group $\lambda_i(\langle a_i\rangle)$. The older dependencies are preserved: the image of a lifted map is its original image in copy zero, restrictions there are the original restrictions, and idempotents and their order are preserved by the lift. More explicitly, in $C_n$ the orbit for $R_{i+1}\to R_i$ is
\[
 \{C_i\times\{j\}\times\{0\}^{n-i-1}:j=0,1,2\},
\]
and the two translators are the lifts through $\lambda_{i+1,n}$ of $p$ and $q$ at that extension step. Their images are the zero and first members of this orbit, and the image of $b_{i+1,n}$ is mapped onto each of those images by the respective translator. Sandwiching their product by $b_{i,n}$ gives $\lambda_{i,n}(a_i)$, a generator of $R_i$. This gives the claimed chain. The inequality $e_n<b_n$ follows from $e_1<1_{C_1}$ and injectivity of the lifts. Theorem~\ref{thm:CD} gives $\cpx(T_n)\geq n$, and Lemmas~\ref{lem:rank} and~\ref{lem:rowforms} give the reverse inequality.
\end{proof}

\subsection{Undo identities and separation of fibres}
\begin{lemma}[Row undo identities]\label{lem:undo}
For every $t\in T_n$, there exist $u,v\in T_n$ such that
\begin{equation}\label{eq:undo}
 ute_n=e_n,\qquad e_ntv=e_n.
\end{equation}
\end{lemma}
\begin{proof}
For $n=1$ use the inverse of $t$ in $T_1$. Suppose the identities hold at level $i$ and take $t\in T_{i+1}$. For a power of $\tau$ use its inverse. Otherwise write $t=\tau^\alpha\lambda_i(f)\tau^\beta$ with $f\in T_i$. Apply the first induction identity to $fa_i^{\delta(\beta)}\in T_i$, choosing $u_0\in T_i$ with $u_0fa_i^{\delta(\beta)}e_i=e_i$. Then $u=\lambda_i(u_0)\tau^{-\alpha}$ satisfies
\[
u t e_{i+1}=\lambda_i(u_0fa_i^{\delta(\beta)}e_i)=e_{i+1}.
\]
Apply the second identity to $a_i^{\delta(\alpha)}f\in T_i$, choosing $v_0\in T_i$ with $e_i a_i^{\delta(\alpha)}fv_0=e_i$. Then $v=\tau^{-\beta}\lambda_i(v_0)$ satisfies $e_{i+1}tv=e_{i+1}$ by \eqref{eq:liftmult}.
\end{proof}

Define the family of nonempty row fibres
\begin{equation}\label{eq:fibres}
\mathcal D_n=\{\rho^{-1}(c):\rho\in Q_n,\ c\in C_n,\ \rho^{-1}(c)\ne\varnothing\}.
\end{equation}
\begin{lemma}[Fibre separation]\label{lem:fibres}
For every $j\in K_n$, every $\rho\in Q_n$ restricts to an injection on $C_nj$. Consequently,
\begin{equation}\label{eq:separation}
 |D\cap C_nj|\leq 1\quad(D\in\mathcal D_n,\ j\in K_n).
\end{equation}
Moreover, if $D\in\mathcal D_n$ and $\rho\in Q_n$, then $\rho^{-1}(D)$ is empty or belongs to $\mathcal D_n$.
\end{lemma}
\begin{proof}
The product $j\rho$ lies in $K_n$, so $|C_nj\rho|=|C_nj|=5$ by Lemma~\ref{lem:rowforms}. This gives injectivity and \eqref{eq:separation}. For the last assertion, write $D=(\rho')^{-1}(c)$ for some $\rho'\in Q_n$; then $\rho^{-1}(D)=(\rho\rho')^{-1}(c)$, using right actions.
\end{proof}

\section{Coupled row and column actions and the middle \texorpdfstring{$\J$}{J}-class}\label{sec:coupled}
Fix $n\geq1$ for the remainder of the construction, write $C=C_n$, $e=e_n$, $d=d_n$, $b=b_n$, and put $k=n+2$. Let
\[
 A=\{0,1,\ldots,k-1\},\quad A'=\{0',1',\ldots,(k-1)'\},\quad B=A\mathbin{\dot\cup}A'.
\]
Let $\sigma=(0\ 1\ 2)$ on $A$, fixing every other point, and define the following two column idempotents of rank $k$:
\begin{align*}
 i f_A&=i,& i'f_A&=i\sigma,\\
 i f_{A'}&=i',& i'f_{A'}&=i'.
\end{align*}
Each restricts to a bijection on either of $A,A'$, with image its designated copy. In particular, every nonempty product of these idempotents has rank $k$ and restricts to a bijection on either copy. We shall need no enumeration of the column monoid they generate.

The transformation set is
\[
 X_n=(C\times B)\mathbin{\dot\cup}\{*\}.
\]
All transformations below fix $*$. Its cardinality is $2k|C|+1=2(n+2)3^{n+1}+1$. For $t\in T_n$ define the upper lift by
\[
 (c,z)\widehat t=(ct,z).
\]
Write $\widehat T=\{\widehat t:t\in T_n\}$, which is isomorphic to $T_n$. Define the middle generator $E$ by
\begin{equation}\label{eq:E}
 (c,z)E=(ce,zF_{ce}),\qquad
 F_y=\begin{cases} f_{A'}&y=4,\\f_A&y\in\{1,5,7,8\}.\end{cases}
\end{equation}
Here $F_y$ depends on the \emph{output} row $y$, not the input row $c$. Since $e$ is idempotent and each $F_y$ is idempotent, so is $E$. Its image consists of the rows $Y$ carrying the indicated column copies, together with $*$. Thus $\rk(E)=5k+1$. Define $U=\langle\widehat T,E\rangle$ and let $J=J_n=U\setminus\widehat T$. We will show that $J$ is a regular $\J$-class of the full semigroup.

\begin{lemma}[Form of middle words]\label{lem:middle}
Every word in $U$ involving $E$ has row action $j\in K_n$ and rank $5k+1$. For each output row $y\in Cj$, the column action is a function of the input column alone, and is the same for every input row mapped to $y$. It is a nonempty product of $f_A,f_{A'}$, with image one of $A,A'$. In particular $J$ consists precisely of the elements represented by words involving $E$ and is an ideal of $U$.
\end{lemma}
\begin{proof}
The row action is obtained by replacing $\widehat t$ by $t$ and $E$ by $e$, and lies in $K_n$ if the word involves $E$. Before the first $E$ all column actions are the identity. If the row action before the first $E$ is $t_0\in T_n$, then its output row is $ct_0e$ and its column function is $F_{ct_0e}$, by \eqref{eq:E}. In particular any two original input rows with the same output row after the first $E$ have identical column functions. By Lemma~\ref{lem:fibres}, every later row factor is injective on the current five-row image (the image of an element of $K_n$). Thus two distinct occupied rows cannot coalesce, and the column function can be assigned unambiguously to each new output row. Subsequent factors either leave columns unchanged or postcompose with one of $f_A,f_{A'}$. Each such postcomposition is injective on the current column copy and leaves a full column copy as image. This proves the asserted form and rank by induction on the word length. Upper words have row rank at least nine and column rank $2k$, so they cannot have rank $5k+1$. The ideal assertion follows from word concatenation.
\end{proof}

\subsection{The middle cyclic group of order nine}
The lift of the lowest row identity $b$ is $\widehat b$, and $E<\widehat b$. Let $\widehat d$ be the lift of $d=d_n$ and $E'=\widehat d E\widehat d$. The last upper group is $\{\widehat b,\widehat d\}\cong \mathbb Z_2$, with identity $\widehat b$ and image $(C_1^{(n)}\times B)\cup\{*\}$; its nonidentity element acts there by $d_1$ on rows and the identity on columns. The middle image and its translate are
\begin{align*}
 X_{\mathrm{mid}}=X_nE
   &=\big((Y\setminus\{4\})\times A\big)\cup(\{4\}\times A')\cup\{*\},\\
 X_nE'=X_{\mathrm{mid}}\widehat d
   &=\big((Z\setminus\{3\})\times A\big)\cup(\{3\}\times A')\cup\{*\}.
\end{align*}
Here $Y,Z$ are regarded as subsets of $C_1^{(n)}$. These two distinct sets constitute the orbit of $X_{\mathrm{mid}}$ under $\{\widehat b,\widehat d\}$. Since $\widehat d^2=\widehat b$ and $E<\widehat b$, $E'$ is idempotent with image $(X_nE)\widehat d$. Both $E,E'$ are translators for the step from the upper cyclic group to a group with identity $E$. In fact, $X_nE=X_n\widehat b E$ and $X_nE'=X_n\widehat b E'$ since both idempotents lie below $\widehat b$.

Put $g=EE'E$. Its row action on $Y$ is $(1\ 7\ 4)$, with 5 and 8 fixed, by the seed computation. For the column action on $X_nE$, the following table gives the exact action of $g$, writing $i\in A$ and keeping primes to indicate the column copy:
\begin{equation}\label{eq:gtable}
\begin{array}{c|c|c}
\text{input}&\text{intermediate point after }E'&\text{output after }E\\\hline
(1,i)&(3,i')&(7,i\sigma)\\
(7,i)&(0,i)&(4,i')\\
(4,i')&(6,i\sigma)&(1,i\sigma)\\
(5,i)&(5,i)&(5,i)\\
(8,i)&(8,i)&(8,i)
\end{array}
\end{equation}
The first $E$ in $g$ is the identity on this image. The row action and the column bijections show that $g$ induces a permutation on $X_nE$; since $Eg=gE=g$, it belongs to $H(E)$ in $U$. Its cube acts on the columns of each of the rows $1,7,4$ by $\sigma^2$ (using the matching labels on $A'$), and fixes the other two rows and the sink. Therefore
\[
 g^9=E,\qquad g^3\ne E,
\]
and $G_{\mathrm{mid}}=\langle g\rangle$ is cyclic of order nine. The equality $g^9=E$ as transformations of $X_n$ follows from $Eg=g$ and equality on $X_nE$. Since $g$ is a product of the two idempotent translators, the dependency from the last upper group to $G_{\mathrm{mid}}$ is essential. It is important that the row cycle has order three but its lift has order nine: the extra cyclic action persists within an individual row.

\subsection{Rees matrix structure of the middle \texorpdfstring{$\J$}{J}-class}\label{sec:reesmiddle}
{\it This subsection describes the internal structure of the middle $\J$-class and may be skipped on a first reading, since no subsequent proof depends on it.}

By Lemma~\ref{lem:middle}, $J=U\setminus\widehat T$ is an ideal of $U$. We give its completely simple Rees matrix representation explicitly. In the full monoid $S_n$, the set $J$ is a middle $\J$-class, not an ideal, as will be established in Sections~\ref{sec:parallel} and~\ref{sec:max}. To avoid confusion with the row factor $P_n$ introduced below, denote its structure matrix by $\mathbb{P}_n$ (blackboard bold). All entries are nonzero, and in suitable coordinates they take just two values in $\mathbb Z_9$.

Fix $k=n+2$ throughout the following recursion. For $1\leq i\leq n$, apply the construction with row-dependent column actions of this section to $C_i$ with the same column set $B$, and write $U_i^{(k)}$, $E_i$ and $J_i^{(k)}$ for its upper-and-middle monoid, distinguished idempotent and ideal consisting of the elements represented by words containing $E_i$, respectively. Thus $U_n^{(k)}=U$, $E_n=E$ and $J_n^{(k)}=J$. Write $\widehat d_i$ for the lift of $d_i$ and $h_i=E_i\widehat d_iE_i$. The group identity in $\langle h_i\rangle$ is $E_i$; in matrix entries it is denoted by $1$.

\paragraph{The seed.} On the image of $E_1$, the element $h_1$ acts as
\[
 (1,z)h_1=(4,z'),\qquad (4,z')h_1=(7,z\sigma),\qquad (7,z)h_1=(1,z),
\]
for $z\in A$, using the matching column labels; rows 5 and 8 and the sink are fixed. Thus $h_1$ has order nine, and $h_1^2=E_1(\widehat d_1E_1\widehat d_1)E_1$. As $\widehat d_1^2=1$, every word containing $E_1$ reduces to a form
\[
 \widehat d_1^\alpha h_1^m \widehat d_1^\ell,
 \qquad \alpha,\ell\in\{0,1\},\quad m\in\mathbb Z_9,
\]
where $h_1^0=E_1$. The two choices of $\alpha$ give distinct kernels: their projected row kernels are those of $e_1$ and $d_1e_1$. For example, rows $0,4$ are identified by $e_1$ but not by $d_1e_1$. The two choices of $\ell$ give distinct images with row projections $Y,Z$. For fixed $\alpha,\ell$, the nine powers are distinct since multiplication on either side by $\widehat d_1$ is invertible. These normal forms are therefore unique.

With $I_1=\Lambda_1=\mathbb Z_2$, the set $J_1^{(k)}$ is isomorphic to $\mathcal M(\mathbb Z_9;I_1,\Lambda_1,\mathbb{P}_1)$, with multiplication $(\alpha,\gamma,\ell)(s,\gamma',j)=(\alpha,\gamma\mathbb{P}_1(\ell,s)\gamma',j)$ and
\[
 \mathbb{P}_1=\begin{pmatrix}1&\xi\\\xi&1\end{pmatrix},
\]
where $\xi$ is the abstract generator corresponding to $h_1$. Indeed, sandwiching $\widehat d_1^{\ell+s}$ between $E_1$ gives $E_1$ if $\ell+s$ is even and $h_1$ otherwise.

\paragraph{The recursion.} The row lift $\lambda_i$ extends to transformations with row-dependent column actions by first applying the upper lift of the three-block collapse $p$ on the row coordinate (leaving columns unchanged), then applying a transformation of $(C_i\times B)\mathbin{\dot\cup}\{*\}$ in copy zero. Denote this extended lift by $\widetilde\lambda_i$; it fixes the common sink, is an injective semigroup homomorphism, and $E_{i+1}=\widetilde\lambda_i(E_i)$. Write $\widehat\tau$ for the three-block cyclic permutation acting on rows alone. The analogue of \eqref{eq:liftmult} is
\[
 \widetilde\lambda_i(f)\widehat\tau^j\widetilde\lambda_i(t)
 =\widetilde\lambda_i(f\widehat a_i^{\delta(j)}t),
 \qquad j\in\mathbb Z_3.
\]
This follows directly from the definition of the collapse, including at the fixed sink. In particular $h_{i+1}=\widetilde\lambda_i(h_i)$, and every middle word has the form
\begin{equation}\label{eq:reesnormal}
 \widehat\tau^u\widetilde\lambda_i(f)\widehat\tau^v,
 \qquad u,v\in\mathbb Z_3,\quad f\in J_i^{(k)}.
\end{equation}
Conversely all these words belong to $J_{i+1}^{(k)}$.

We verify uniqueness of these normal forms by induction, including the distinction of their kernel and image indices. First, for every $\rho\in K_i$ one has $a_i\rho\ne\rho$. At the seed, $d_1e_1\ne e_1$ (for example on point $0$). Every word in $K_1$ begins with either $e_1$ or $d_1e_1$, and the remaining factors are injective on their five-point image; precomposition by $d_1$ changes the output of some point, since it interchanges these initial maps. At the next stage the restrictions of a row word to the three input copies, expressed in $C_i$ coordinates, are two copies of $\rho$ and one of $a_i\rho$, followed by the same output-copy embedding. They are not all equal, by induction, and precomposition by the top cycle rotates the exceptional copy. This proves the assertion for all $i$.

For the normal form \eqref{eq:reesnormal}, let $\rho\in K_i$ be the row action of $f$. The row kernel can be recovered from the full transformation kernel: two input rows are equivalent under the row kernel if and only if some pair of their column points have equal outputs. Indeed, Lemma~\ref{lem:middle} gives a common full output column copy for rows with the same output row; different output rows have disjoint images. For each pair of distinct input copies compare the points with the same inner row coordinate $x\in C_i$. For the two nonexceptional copies these points are equivalent for every $x$; for a pair involving the exceptional copy they fail to be equivalent for at least one $x$, since $a_i\rho\ne\rho$. Thus the row kernel identifies the unique exceptional copy and determines $u$. Restricting the full kernel to a nonexceptional copy recovers the inner kernel of $f$. The occupied output copy determines $v$, and restriction of the image to that copy recovers the inner image of $f$ (with the common sink). Finally, if two normal forms have equal transformations, their $u,v$ agree; cancelling the invertible outer cycles and using injectivity of the lift gives equality of their inner factors. Together with the seed calculation this proves uniqueness and the asserted distinctness of kernel and image indices.

Put $I_{i+1}=\mathbb Z_3\times I_i$ and $\Lambda_{i+1}=\mathbb Z_3\times\Lambda_i$. Let $s_i$ be the permutation of $I_i$ which adds one to its outermost index (modulo two for $i=1$ and modulo three otherwise). In the preceding normal forms, left multiplication by $\widehat a_i$ acts by $s_i$ on the kernel index and leaves the group and image coordinates unchanged. Define
\[
 \mathbb{T}_i(\ell,\alpha)=\mathbb{P}_i(\ell,s_i(\alpha)).
\]
Then the structure matrix at the next stage is given, with rows indexed by $(v,\ell)$ and columns by $(u,\alpha)$, by
\begin{equation}\label{eq:reesrecursion}
 \mathbb{P}_{i+1}((v,\ell),(u,\alpha))
 =\mathbb{P}_i(\ell,s_i^{\delta(v+u)}(\alpha)),
 \qquad
 \mathbb{P}_{i+1}=\begin{pmatrix}
 \mathbb{P}_i&\mathbb{T}_i&\mathbb{P}_i\\
 \mathbb{T}_i&\mathbb{P}_i&\mathbb{P}_i\\
 \mathbb{P}_i&\mathbb{P}_i&\mathbb{T}_i
 \end{pmatrix}.
\end{equation}
The sum $v+u$ is taken modulo three. To verify the formula, multiply two normal forms \eqref{eq:reesnormal}: the intervening power of $\widehat\tau$ gives the factor $\widehat a_i^{\delta(v+u)}$ immediately before the second inner factor. The Rees multiplication at level $i$ then gives precisely the indicated matrix entry. This proves inductively that the normal-form bijection is an isomorphism of semigroups. In particular, for $n=2$ the blocks are $\mathbb{P}_1$ and $\mathbb{T}_1=\left(\begin{smallmatrix}\xi&1\\1&\xi\end{smallmatrix}\right)$.

For $J_n=J$, we obtain
\[
 J_n\cong\mathcal M(\mathbb Z_9;I_n,\Lambda_n,\mathbb{P}_n),
 \qquad |I_n|=|\Lambda_n|=2\cdot3^{n-1},
 \qquad |J_n|=4\cdot9^n.
\]
Thus $J_n$ is completely simple, with $2\cdot3^{n-1}$ $\mathcal R$-classes and the same number of $\mathcal L$-classes, and every maximal subgroup is cyclic of order nine. Since $J_n$ is a simple semigroup and an ideal of $U$, it is the minimal ideal of $U$ and constitutes a single regular $\J$-class of $U$. The recursion uses only the entries $1,\xi$; it does not require normalization of the structure matrix. In particular, the deleted class has the same local group at every stage, even though the complexity jump grows with $n$.

\section{The lower transformations and the critical interface}\label{sec:lower}
Let $B_0=A\setminus\{2\}$, so $|B_0|=n+1$, and put $D_{\mathrm{low}}=e^{-1}(1)\in\mathcal D_n$. Define three idempotents on $A$ by
\[
 \kappa_0:2\mapsto1,\qquad \kappa_1:0\mapsto2,\qquad \kappa_2:1\mapsto0,
\]
fixing all other points in each case. In attractor-cycle notation, $\kappa_0=[2,1]$, $\kappa_1=[0,2]$, and $\kappa_2=[1,0]$. Define $L_i$ for $i=0,1,2$ by
\begin{equation}\label{eq:Li}
 (c,z)L_i=\begin{cases}
 (1,z f_A \kappa_i),&c\in D_{\mathrm{low}},\\
 *,&c\notin D_{\mathrm{low}}.
 \end{cases}
\end{equation}
Here $f_A \kappa_i$ means the composite $B\to A\to A$. Each $L_i$ is idempotent since $1\in D_{\mathrm{low}}$ and $f_A$ fixes $A$. Let $F=L_0$. Its image is $(\{1\}\times B_0)\cup\{*\}$, and $F<E$: indeed, $c\in D_{\mathrm{low}}$ if and only if $ce\in D_{\mathrm{low}}$, and for such $c$ one has $F_{ce}=f_A$, whence $EF=F$. Also $E$ fixes the image of $F$, whence $FE=F$.

For $\theta\in\T(B_0)$ define $\overline \theta$ by
\begin{equation}\label{eq:lowerlift}
 (c,z)\overline \theta=\begin{cases}
 (1,(z f_A \kappa_0)\theta),&c\in D_{\mathrm{low}},\\
 *,&c\notin D_{\mathrm{low}}.
 \end{cases}
\end{equation}
The map $\theta\mapsto\overline \theta$ is an injective homomorphism, with $\overline{1_{B_0}}=F$. In particular $\overline{\T(B_0)}$ is a copy of the full transformation monoid on $n+1$ points, whose elements fix the sink. Set
\begin{equation}\label{eq:Sdef}
 S_n=\langle\widehat T,E,L_0,L_1,L_2,\overline{\T(B_0)}\rangle,
 \qquad M_n=S_n\setminus J.
\end{equation}
One can replace $\overline{\T(B_0)}$ in the generating set by the lifts of a transposition, a full cycle, and a rank-$n$ elementary collapse on $B_0$. These generate the full transformation monoid: the transposition of the first two points and the full cycle (in the same ordering) generate the symmetric group, and conjugates of the collapse generate the singular transformations together with that group. For $n=1$, the full cycle is the transposition itself. The zero map (every point maps to $*$) belongs to $S_n$, since $F\widehat d F=0$: the first $F$ has image row 1, $\widehat d$ sends that row to 0, and $0\notin D_{\mathrm{low}}$.

\begin{proposition}[Critical dependency across the middle--lower interface]\label{prop:interface}
The step from $G_{\mathrm{mid}}=\langle g\rangle$ to $G_{\mathrm{low}}=\overline{\operatorname{Sym}(B_0)}$, with respective identities $E>F$, is a critical dependency.
\end{proposition}
\begin{proof}
The upper image for this step is $X_{\mathrm{mid}}$ and the smaller image is $X_nF=(\{1\}\times B_0)\cup\{*\}$. The group $G_{\mathrm{low}}$ consists of the lifts of all permutations of $B_0$, with identity $F$; it acts on $X_nF$ as $\operatorname{Sym}(B_0)$ on row 1 and fixes the sink. By \eqref{eq:gtable}, $g$ cycles rows $1,7,4$ and $g^3$ stabilizes each of these rows, acting on its columns by $\sigma^2$ (using matching labels in $A'$). Thus the orbit of $X_nF$ under $G_{\mathrm{mid}}$ consists of the nine sets
\[
 \big\{(\{y\}\times(A_y\setminus\{j_y\}))\cup\{*\}:
          y\in\{1,7,4\},\ j\in\{0,1,2\}\big\},
\]
where $A_1=A_7=A$, $A_4=A'$, $j_1=j_7=j$ and $j_4=j'$. In particular the images of the three idempotents $L_0,L_1,L_2$ are
\begin{align*}
 X_nL_0&=(\{1\}\times(A\setminus\{2\}))\cup\{*\},\\
 X_nL_1&=(\{1\}\times(A\setminus\{0\}))\cup\{*\},\\
 X_nL_2&=(\{1\}\times(A\setminus\{1\}))\cup\{*\}.
\end{align*}
They belong to the displayed orbit. Since $Y\cap D_{\mathrm{low}}=\{1\}$ and row 1 of $X_nE$ carries all of $A$, we have $X_nEL_i=X_nL_i$ for each $i$. This proves the translator condition for each $L_i$.

On the two distinguished columns, the word $L_1L_2L_0$ acts by
\[
 0\xrightarrow{L_1}2\xrightarrow{L_2}2\xrightarrow{L_0}1,
 \qquad 1\xrightarrow{L_1}1\xrightarrow{L_2}0\xrightarrow{L_0}0,
\]
and fixes all columns of $B_0\setminus\{0,1\}$ and the sink. Thus $FL_1L_2L_0F$ is the lift of the transposition $(0\ 1)$ in $G_{\mathrm{low}}$. The group $G_{\mathrm{low}}$ is the normal closure in $G_{\mathrm{low}}$ of the subgroup generated by this lift, proving the assertion.
\end{proof}
\begin{remark}
The proof exhibits a single permutation such that the lower group is the normal closure of the subgroup generated by that permutation, rather than a family of translator words whose induced permutations generate the lower group. This is precisely the point at which the critical-dependency criterion is used in place of establishing the stronger essential-dependency criterion. For $n=1$, the transposition itself generates $G_{\mathrm{low}}\cong\mathbb Z_2$, so this step is also essential. In general we do not need to determine the full group of translator permutations.
\end{remark}

\subsection{The remaining lower chain}
Order the points of $B_0$ by increasing labels, and let $B_r$ denote its first $r$ points ($2\leq r\leq n+1$). Write $z_0=0$ for the first point. Let $\pi_r:B_0\to B_r$ fix $B_r$ and map every point outside $B_r$ to $z_0$. We regard $\pi_r$ as a transformation of $B_0$ via inclusion of $B_r$, and use $\overline{\pi_r}$ for its lift to $X_n$. The maps $\overline{\pi_r}$ form a strictly descending chain of idempotents as $r$ decreases. Let
\[
 G_{\mathrm{low},r}=\{\overline{\pi_r\gamma}:\gamma\in\operatorname{Sym}(B_r)\}
 \cong \operatorname{Sym}(B_r),
\]
where the notation uses the composite from $B_0$ into $B_r$. This is a subgroup with identity $\overline{\pi_r}$, with image
\[
 X_{\mathrm{low},r}=X_n\overline{\pi_r}=(\{1\}\times B_r)\cup\{*\}.
\]
The group acts on this image by all permutations of $B_r$ in row 1, fixing $*$. Its initial member $G_{\mathrm{low},n+1}$ is $G_{\mathrm{low}}$.

For each $r\geq3$, let $\beta_1,\beta_2$ be any two distinct points of $B_{r-1}$ and let $\beta_3$ be the last point of $B_r$. Then $B_{r-1}=B_r\setminus\{\beta_3\}$. Define three maps of $B_0$ by applying $\pi_r$ followed, respectively, by the elementary collapses
\[
 \beta_1\mapsto\beta_3,\qquad \beta_2\mapsto\beta_1,\qquad \beta_3\mapsto\beta_2,
\]
each fixing all other points in $B_r$. These are idempotents on $B_0$ since their images are fixed pointwise. The orbit of $X_{\mathrm{low},r-1}$ under $G_{\mathrm{low},r}$ is
\[
 \{(\{1\}\times (B_r\setminus\{\beta\}))\cup\{*\}:\beta\in B_r\}.
\]
The three lifted maps have images corresponding respectively to $\beta=\beta_1,\beta_2,\beta_3$ in this orbit. Each maps $X_{\mathrm{low},r}$ onto its whole image, since $\pi_r$ fixes $B_r$ and the elementary collapse maps $B_r$ onto the indicated subset. Thus their lifts are idempotent translators for the step $G_{\mathrm{low},r}\to G_{\mathrm{low},r-1}$. In the displayed order their product interchanges $\beta_1,\beta_2$ on $B_{r-1}$ and fixes the remaining points. Sandwiching by $\overline{\pi_{r-1}}$ therefore produces the lift of $(\beta_1\ \beta_2)$ in $G_{\mathrm{low},r-1}$. Since $\beta_1,\beta_2$ were arbitrary distinct points of $B_{r-1}$, the translator words realize every transposition of $B_{r-1}$. These transpositions generate $\operatorname{Sym}(B_{r-1})$, so the entire subgroup $G_{\mathrm{low},r-1}$ is realized by sandwiched translator words. Thus each step $G_{\mathrm{low},r}\to G_{\mathrm{low},r-1}$ is essential, not merely critical. When $n=1$ there are no further lower steps.

\section{The lower ideal and the parallel upper bound}\label{sec:parallel}
The key to the construction is the fibre separation property \eqref{eq:separation}. It ensures that multiplying a middle transformation by a lower transformation cannot leave a row-dependent column action on more than one output row. This section makes that observation precise and proves the complexity of the complement without recourse to a search for absent dependencies.

For $D_0\in\mathcal D_n$, $u\in C$, and $f\in\T(B)$ with $\rk(f)\leq n+1$, define
\begin{equation}\label{eq:Wform}
 w(D_0,u,f):(c,z)\longmapsto
 \begin{cases}
 (u,zf),&c\in D_0,\\
 \ast,&c\notin D_0.
 \end{cases}
\end{equation}
All such transformations fix $*$. Let $\mathcal W_{\mathrm{cand}}$ be the candidate lower family consisting of all such transformations together with zero. Its members have the required form for lower elements, but need not belong to $S_n$; the actual lower ideal is $W=S_n\cap\mathcal W_{\mathrm{cand}}$, as established below.

\begin{lemma}[Closure of the lower family]\label{lem:W}
The set $\mathcal W_{\mathrm{cand}}$ is a subsemigroup, and $U\mathcal W_{\mathrm{cand}}\cup\mathcal W_{\mathrm{cand}}U\subseteq\mathcal W_{\mathrm{cand}}$. Consequently $S_n=U\cup W$, where $W=S_n\cap\mathcal W_{\mathrm{cand}}$ is an ideal of $S_n$. The union is disjoint: every element of $W$ has rank at most $n+2$, whereas every element of $U$ has rank at least $5k+1$.
\end{lemma}
\begin{proof}
Zero is absorbing. For nonzero $w=w(D_0,u,f)$ and $w'=w(D_0',v,f')$, $ww'$ is zero if $u\notin D_0'$, and otherwise is $w(D_0,v,ff')$. The rank of the column function is at most $n+1$ in either nonzero product. For $s\in U$, write $\rho\in Q_n$ for its row action and $\eta_y$ for its column action at output row $y$ (the identity if $s\in\widehat T$). This notation is valid by Lemma~\ref{lem:middle}.

In $ws$, there is only one occupied row before $s$, so
\[
 ws=w(D_0,u\rho,f\eta_{u\rho}).
\]
In $sw$, the row domain is $\rho^{-1}(D_0)$, which is empty or belongs to $\mathcal D_n$ by Lemma~\ref{lem:fibres}. If $s\in\widehat T$, the column action is uniformly $f$, so the product has the required form (or is zero). If $s\in J$, then $|C\rho\cap D_0|\leq1$ by \eqref{eq:separation}. If the intersection is empty the product is zero; otherwise let its unique element be $y$. All surviving input rows of $s$ are sent to $y$, so the column function of $sw$ is uniformly $\eta_yf$. This yields
\[
 sw=w(\rho^{-1}(D_0),u,\eta_yf).
\]
Both nonzero products have column rank at most $n+1$. Thus $U\cup\mathcal W_{\mathrm{cand}}$ is a subsemigroup in which $\mathcal W_{\mathrm{cand}}$ is an ideal. All the lower generators in \eqref{eq:Sdef} have the form \eqref{eq:Wform}. Therefore $S_n\subseteq U\cup\mathcal W_{\mathrm{cand}}$, giving the asserted decomposition. The rank assertions follow from Lemma~\ref{lem:middle} and from the single-row image in \eqref{eq:Wform}, counting also the sink.
\end{proof}

In particular, $M_n=\widehat T\cup W$ is a submonoid. We now bound its complexity by constructing two factors. On $C$, let $P_n$ be the monoid of partial transformations consisting of $T_n$, all partial constant maps, and the empty map. A partial constant has arbitrary nonempty domain and a single image point; undefined points remain undefined under composition. This is closed under composition: multiplying by a partial constant on either side gives a partial constant or the empty map. On $B$ let
\[
 V_n=\{1_B\}\cup\{f\in\T(B):\rk(f)\leq n+1\}.
\]
The latter is a monoid since ranks cannot increase under multiplication.

\begin{proposition}[Parallelization]\label{prop:parallel}
The two factors satisfy $\cpx(P_n)=\cpx(V_n)=n$, and $M_n\prec P_n\times V_n$. In particular $\cpx(M_n)=n$.
\end{proposition}
\begin{proof}
For $P_n$, adjoin a fixed sink to $C$ to realize partial transformations as total transformations. The partial constants and the empty map then have ranks at most two and support no nontrivial subgroup. The remaining ranks come from the $n$ ranks of $T_n$. Lemma~\ref{lem:rank} therefore gives $\cpx(P_n)\leq n$, and the inclusion of $T_n$ gives equality by Lemma~\ref{lem:upper}.

The only full-rank transformation of $V_n$ is the identity, so the only ranks that can support nontrivial groups are $2,\ldots,n+1$. Hence $\cpx(V_n)\leq n$. It contains a copy of $\T(B_0)$, for instance by choosing an idempotent retraction onto $B_0$ and lifting transformations through it. The lower chain of symmetric groups and elementary collapses described in Section~\ref{sec:lower} also works on $B_0$ itself before lifting to $X_n$; its images are the sets $B_r$, without the common sink. Theorem~\ref{thm:CD} therefore gives $\cpx(\T(B_0))\geq n$. Thus $\cpx(V_n)=n$.

Define a homomorphism from $P_n\times V_n$ to transformations of $X_n$ by
\[
 (c,z)\Phi(p,f)=\begin{cases}
 (cp,zf),&c\in\dom(p),\\
 *,&c\notin\dom(p),
 \end{cases}
 \qquad *\Phi(p,f)=*.
\]
That it is a homomorphism follows directly from the composition of partial row maps and total column maps. In particular the empty row map produces zero regardless of the column function. The upper element $\widehat t$ is $\Phi(t,1_B)$, and $w(D_0,u,f)$ is $\Phi(p,f)$ for the partial constant $p$ with domain $D_0$ and value $u$. Thus $M_n$ is a subsemigroup of the image of $\Phi$, and the preimage of $M_n$ under $\Phi$ is a subsemigroup mapping onto it. This proves the division. Axiom~I for complexity gives
\[
 \cpx(M_n)\leq\cpx(P_n\times V_n)=\max\{n,n\}=n.
\]
Finally, $\widehat T\subseteq M_n$ and $\cpx(\widehat T)=n$, proving equality.
\end{proof}

\section{The deleted \texorpdfstring{$\J$}{J}-class and maximality}\label{sec:max}
It remains to show that $J$ is a single regular $\J$-class of $S_n$ and that adjoining any of its elements to $M_n$ regenerates $S_n$. The proof uses the two undo identities of Lemma~\ref{lem:undo} and the preservation of column rank established in Lemma~\ref{lem:middle}.

\begin{lemma}[Regeneration of the middle idempotent]\label{lem:regen}
For every $j\in J$ there exist $u,v\in T_n$ such that the transformation $j_0=\widehat u j\widehat v$ has the same kernel and image as $E$. Consequently $j_0^m=E$ for some positive integer $m$.
\end{lemma}
\begin{proof}
Write
\[
 j=\widehat t_0 E\widehat t_1 E\cdots E\widehat t_\ell,
 \qquad t_i\in T_n,\quad\ell\geq1.
\]
This expression contains exactly $\ell$ factors equal to $E$, allowing identity upper factors. Choose $u,v\in T_n$ with $ut_0e=e$ and $et_\ell v=e$, using \eqref{eq:undo} separately for $t_0,t_\ell$. Then $\widehat u\widehat t_0 E=E$ as transformations of $X_n$: the row action is $ut_0e=e$ and the column function in \eqref{eq:E} is determined by the same output row. In the resulting word for $j_0$, every factor following the first $E$ is injective on the current image, as proved in Lemma~\ref{lem:middle}. Therefore $j_0$ has exactly the kernel of $E$.

For the image, the final occurrence of $E$ has row image $Y$ and places the whole column copy $A$ or $A'$ prescribed by \eqref{eq:E} on each row, regardless of the preceding factors: immediately before it the columns are either all of $B$ or a full copy of $A$ or $A'$, and it maps each of these onto the prescribed copy. The row image after the final occurrence is all of $Y$ by the rank-five property. Hence the image after that occurrence of $E$ is $X_nE$. The subsequent upper action $\widehat{t_\ell v}$ fixes this image pointwise, since $et_\ell v=e$ and the columns are unchanged. Thus $X_nj_0=X_nE$.

The idempotent $E$ has an image which is a transversal of its kernel classes. The equality of kernels and images shows that $j_0$ restricts to a permutation of $X_nE$ and is constant on the kernel classes of $E$. If $m$ is the order of that permutation, then $j_0^m$ acts identically on $X_nE$ and has kernel equal to that of $E$, so $j_0^m=E$.
\end{proof}

\begin{proposition}[Maximal proper subsemigroup]\label{prop:max}
The set $J$ is a regular $\J$-class of $S_n$, and $M_n=S_n\setminus J$ is a maximal proper subsemigroup.
\end{proposition}
\begin{proof}
Each $j\in J$ is a word containing $E$, hence $j\leq_{\J}E$. By Lemma~\ref{lem:regen}, $E=(\widehat u j\widehat v)^m$, so $E\leq_{\J}j$. All members of $J$ are therefore $\J$-equivalent to $E$. No element outside $J$ has its rank: the upper elements have rank at least $18k+1$, while the lower elements have rank at most $n+2=k$. Rank is constant on $\J$-classes, so $J$ is exactly the $\J$-class of the idempotent $E$ and is regular. It is not an ideal of $S_n$, since $F<E$ and $F\in W$.

We have already shown that $M_n=\widehat T\cup W$ is a submonoid, and $E\notin M_n$. For any $j\in J$, Lemma~\ref{lem:regen} gives $E\in\langle M_n,j\rangle$. All other generators in \eqref{eq:Sdef} belong to $M_n$, whence $\langle M_n,j\rangle=S_n$. Thus there is no proper intermediate subsemigroup between $M_n$ and $S_n$, as required.
\end{proof}

\section{The exact ambient complexity}\label{sec:complexity}
\begin{proof}[Proof of Theorem~\ref{thm:main}]
The $n$ upper group levels of Lemma~\ref{lem:upper} lift through $t\mapsto\widehat t$. Explicitly, for $i=n,n-1,\ldots,1$ the groups, identities and image sets in $S_n$ are
\begin{align*}
 G_{\mathrm{up},i}&=\{\widehat t:t\in R_i\},\\
 \widehat b_{i,n}&=\widehat{\lambda_{i,n}(1_{C_i})},\\
 X_{\mathrm{up},i}&=(C_i^{(n)}\times B)\cup\{*\}.
\end{align*}
The group $G_{\mathrm{up},i}$ acts as $R_i$ on the row coordinate, fixing each column label and the sink. For each adjacent upper step $G_{\mathrm{up},i+1}\to G_{\mathrm{up},i}$ the orbit consists of
\[
 \{((C_i\times\{j\}\times\{0\}^{n-i-1})\times B)\cup\{*\}:
       j=0,1,2\}.
\]
The two row translators exhibited in Lemma~\ref{lem:upper} lift to idempotents with images the members for $j=0,1$, respectively; each maps $X_{\mathrm{up},i+1}$ onto its full image. Their sandwiched product induces the lifted generator of $R_i$ on $X_{\mathrm{up},i}$. In particular the upper essential dependencies remain essential.

Place next the group $G_{\mathrm{mid}}$ with identity $E$, and then the $n$ lower groups $G_{\mathrm{low},n+1},\ldots,G_{\mathrm{low},2}$ of Section~\ref{sec:lower}. The idempotents are strictly descending: the upper chain ends in $\widehat b>E$, $E>F=\overline{\pi_{n+1}}$, and the remaining lower chain is strict. The first $n-1$ steps are essential, the step to $G_{\mathrm{mid}}$ is essential by \eqref{eq:gtable}, the step to $G_{\mathrm{low},n+1}$ is critical by Proposition~\ref{prop:interface}, and each remaining step is essential by the lower-chain construction. Thus all steps other than the middle--lower interface have been established to be essential; at that interface the critical condition suffices. Theorem~\ref{thm:CD} gives
\[
 \cpx(S_n)\geq 2n+1.
\]

By Lemmas~\ref{lem:rowforms}, \ref{lem:middle} and \ref{lem:W}, the possible ranks of transformations in $S_n$ are among
\begin{equation}\label{eq:ranks}
 \underbrace{\{2k\,(9\cdot3^j)+1:0\leq j<n\}}_{\text{upper: }n\text{ ranks}}
 \ \cup\ \underbrace{\{5k+1\}}_{\text{middle}}
 \ \cup\ \underbrace{\{1,2,\ldots,n+2\}}_{\text{lower}}.
\end{equation}

All ranks in \eqref{eq:ranks} occur: the upper ranks are those of the identities of the groups $G_{\mathrm{up},i}$, the middle rank is that of $E$, and ranks $2,\ldots,n+2$ occur in the embedded full transformation monoid $\overline{\T(B_0)}$. The zero has rank one. In the lower range, ranks one and two support no nontrivial group by Lemma~\ref{lem:rank}, since the sink is fixed. The explicit chain above exhibits a nontrivial subgroup at each of the remaining ranks: $n$ upper, one middle, and $n$ lower ranks. Hence there are exactly $2n+1$ group-bearing ranks. The strictly descending identity idempotents of the displayed chain belong to strictly descending $\J$-classes (their ranks are distinct). Consequently
\[
 2n+1\leq d_G(S_n)\leq2n+1,
 \qquad \cpx(S_n)\leq d_G(S_n)=2n+1.
\]
Together with the critical-dependency lower bound this proves
\[
 \boxed{\cpx(S_n)=d_G(S_n)=2n+1.}
\]
For comparison, Rhodes' spectrum excludes rank one, but not rank two. Deleting $J_n$ removes precisely the middle rank. Therefore
\[
 |\operatorname{Spec}(X_n,S_n)|=2n+2,\qquad
 |\operatorname{Spec}(X_n,M_n)|=2n+1.
\]
The original spectrum bound gives $\cpx(S_n)\leq2n+2$ and $\cpx(M_n)\leq2n+1$. The group-bearing rank bound for $M_n$ is $2n$. Indeed $d_G(M_n)=2n$: removing the middle group from the above chain leaves a strictly descending chain of $2n$ group identities in $M_n$ (by transitivity of the idempotent order), and distinct ranks ensure that the corresponding $\J$-classes in $M_n$ are distinct. No critical dependency across the deleted level is asserted. The parallel-action argument is needed to give the sharp bound $n$ for $M_n$.

Proposition~\ref{prop:parallel} proves $\cpx(M_n)=n$ and its division into the product of the two complexity-$n$ monoids. Proposition~\ref{prop:max} proves maximality and regularity. The cardinality $|X_n|$ was computed in Section~\ref{sec:coupled}, completing the proof.\footnote{For $1\leq n\leq5$, the critical-dependency chain maxima $2n+1$ for $S_n$ and $n$ for $M_n$ were also checked using GAP and the SgpDec implementation of generalized critical dependencies \cite{SgpDecOrbit}. Maximality was checked using \texttt{IsMaximalSubsemigroup} for $n=1,2,3$ and, for $n=4,5$, separate GAP code verifying the regeneration condition $E\in\langle M_n,j\rangle$ for every $j\in J_n$, using the proved Rees matrix structure. These checks provide additional support for the algebraic results.}
\end{proof}

\begin{corollary}\label{cor:gap}
The difference in Krohn--Rhodes complexity between a finite monoid and one of its maximal proper subsemigroups can be arbitrarily large, even when the complement is a single regular $\J$-class. More precisely, the difference $\cpx(S_n)-\cpx(M_n)=n+1$ and the equality $\cpx(S_n)=2\cpx(M_n)+1$ are realized simultaneously for all $n\geq1$.
\end{corollary}

\bigskip
\noindent\textbf{Acknowledgements.}
The author gratefully acknowledges support from the Natural Sciences and
Engineering Research Council of Canada (NSERC), funding reference number
RGPIN-2019-04669. Cette recherche a \'{e}t\'{e} financ\'{e}e par le Conseil de
recherches en sciences naturelles et en g\'{e}nie du Canada (CRSNG),
num\'{e}ro de r\'{e}f\'{e}rence RGPIN-2019-04669.\par

\newpage
\section*{Notation guide}
The notation below distinguishes maps and groups on the row or column set from their lifts to $X_n$.
\begin{center}
\small
\begin{tabular}{@{}p{.24\linewidth}>{\raggedright\arraybackslash}p{.73\linewidth}@{}}
\toprule
Symbol & Meaning \\
\midrule
$C_i,T_i,Q_i,K_i$ & Row set, upper and extended row monoids, and rank-five row ideal \\
$\lambda_i,\lambda_{i,n},\widetilde\lambda_i$ & Single-step and composite row lifts, and extended lift for row-dependent column actions \\
$\widehat t,\overline\theta$ & Upper row lift and lower column lift to $X_n$ \\
$U,J=J_n$ & Upper-and-middle monoid and middle $\J$-class (minimal ideal of $U$) \\
$\widehat d,E,E',F$ & Lift of $d_n$, middle idempotent and its conjugate, lower identity \\
$\mathcal D_n,D_0,D_{\mathrm{low}}$ & Family of nonempty row fibres, generic fibre, distinguished fibre $e^{-1}(1)$ \\
$F_y,\eta_y$ & Column transformations at output row $y$ for $E$ and for elements of $U$, respectively \\
$G_{\mathrm{up},i},G_{\mathrm{mid}},G_{\mathrm{low},r}$ & Upper, middle, and lower subgroups of $S_n$ \\
$H(e)$ & Maximal subgroup with identity $e$ \\
$\mathcal I_{i+1},\mathrm{Tr}_{i+1},\widehat{\mathrm{Tr}}_{i+1}$ & Translator idempotents, induced permutation group, and sandwiched lift \\
$I_i,\Lambda_i,\mathbb{P}_i,\mathbb{T}_i$ & Rees kernel and image index sets, sandwich matrix and its twist \\
$P_n,V_n$ & Partial row and total column factors in the parallelization \\
$\mathcal W_{\mathrm{cand}},W$ & Candidate lower family and actual lower ideal $W=S_n\cap\mathcal W_{\mathrm{cand}}$ \\
$\pi_r,\overline{\pi_r}$ & Retraction on $B_0$ and its lift to $X_n$ \\
\bottomrule
\end{tabular}
\end{center}

\end{document}